\documentclass[11pt]{article}

\usepackage[a4paper,margin=1in]{geometry}

\usepackage{amsmath, amssymb, amsthm,mathtools}
\usepackage{authblk,orcidlink}
\usepackage{hyperref}
\hypersetup{
	colorlinks=true,
	linkcolor=red,
	citecolor=blue,
	urlcolor=blue
}
\usepackage{tikz-cd}
\newtheorem{theorem}{Theorem}[section]
\newtheorem{lemma}[theorem]{Lemma}
\newtheorem{proposition}[theorem]{Proposition}

\theoremstyle{definition}
\newtheorem{definition}[theorem]{Definition}

\theoremstyle{remark}

\newcommand{\V}{\mathcal{V}}
\newcommand{\Bd}{\operatorname{Bd}}
\newcommand{\inn}{\mathbf{i}}
\newcommand{\trr}{\mathbf{t}}
\title{A combinatorial Dold theorem with a combinatorial proof}
\author{Pritam Chandra Pramanik~\orcidlink{0009-0000-8332-3347}\thanks{\texttt{Email: pritam.pramanik.80@tcgcrest.org}}}

\affil{\small Institute for Advancing Intelligence (IAI), TCG CREST, Kolkata, India}
\date{}

\begin{document}
	\maketitle
	
	\begin{abstract}
		The classical Dold theorem is an important topological result with several applications to purely combinatorial problems in topological combinatorics. Therefore, it is of great interest to have a purely combinatorial treatment of Dold's theorem. In this paper, we formulate a combinatorial version of Dold's theorem for $\mathbb{Z}_p$-simplicial complexes and provide a purely combinatorial proof, that is, our formulation and proof do not involve homology, homotopy, or any notion from continuous topology. This combinatorial version provides a unified combinatorial generalization of several $\mathbb{Z}_p$-Borsuk--Ulam or Tucker-type results used in topological combinatorics.
	\end{abstract}
	
	
	
		\section{Introduction}
		The classical Borsuk--Ulam type theorems (see \cite{borsuk-1933, dold-1983}) have many applications in topological combinatorics and combinatorial geometry- see \cite{matousek-2003}. Indeed, a large class of purely combinatorial problems regarding graph and hypergraph colouring were first solved by purely topological means, using some Borsuk--Ulam type results.  Since these are purely topological results with purely combinatorial applications, it is of great interest to obtain combinatorial approaches to these theorems. Indeed, there are combinatorial formulations of such theorems (e.g., Freund and Todd's combinatorial treatment of Tucker's lemma~\cite{freund-todd-1981}, Ziegler's $\mathbb{Z}_p$-Tucker lemma~\cite{ziegler-2002}), which have been fruitful in obtaining clean combinatorial proofs of some of the aforementioned results in combinatorics and graph theory, such as Matou\v{s}ek's proof of Kneser's conjecture~\cite{matousek-2004}, and some of its generalizations to hypergraph colouring due to Ziegler~\cite{ziegler-2002}. See also~\cite{hanke-et-al-2009,meunier-2011} for combinatorial treatments of several Borsuk--Ulam-type theorems and their applications in combinatorics. 
		 
		 The classical Dold theorem may be regarded as the general framework for all the aforementioned combinatorial $\mathbb{Z}_p$-Borsuk--Ulam type results, as they all immediately follow from it. We recall its statement.
		\begin{theorem}[Dold \cite{dold-1983}]
			Suppose $G$ is a finite group with $|G|>1$.
			If $X$ is an $n$-connected $G$-space and $Y$ is a free
			$G$-space of dimension at most $n$, then there exists
			no $G$-equivariant continuous map from $X$ to $Y$.
		\end{theorem}
		
		There is also a homological version of Dold's theorem~\cite{hanke-et-al-2009}. Due to varity of its combinatorial applications, it is of great interest to have a purely combinatorial treatment of Dold's theorem, as also mentioned in \cite{hanke-et-al-2009}. In this paper, our goal is to formulate a purely combinatorial version of Dold's theorem so that it closely approximates the topological counterpart and provides unified combinatorial proofs of the $\mathbb{Z}_p$-Borsuk--Ulam-type results used in topological combinatorics. Here we use the term `combinatorial' in the sense of Ziegler~\cite{ziegler-2002}, i.e., our formulation and proof do not involve homology or any other notions from continuous topology. In order to state our combinatorial formulation of Dold's theorem, we need to borrow some terminology from discrete Morse theory; see~\cite{forman-1998,forman-2002,scoville-2019}.
		
		A \emph{discrete vector field} $\V$ on a simplicial complex $X$ is a collection of ordered pairs of nonempty simplices of the form $(\alpha,\beta)$, such that (i) $\alpha$ is a codimension-one face of $\beta$, and (ii) each nonempty simplex of $X$ is in \emph{at most} one pair of $\V$.
    	A \emph{$\V$-trajectory} is an alternating sequence of simplices of $X$ of the form
			\[\beta_0, \alpha_1, \beta_1, \ldots, \alpha_r,
			\beta_r,\]
			such that, for each $i \in \{1,\ldots,r\}$, $(\alpha_i,\beta_i) \in
			\V$, and $\alpha_i$ is a facet of $\beta_{i-1}$ and $\beta_{i-1}\neq \beta_i$. Such a $\V$-trajectory is said to be \emph{nontrivial closed} if $r > 0$ and $\beta_{r} = \beta_0$. A \emph{gradient vector field} $\V$ on a simplicial complex $X$ is a discrete vector field on $X$ that does not admit any nontrivial closed $\V$-trajectories. A nonempty simplex $\sigma$ is called \emph{$\V$-critical} if it does not appear in any pair of $\V$.
			
		Now let us introduce the \emph{combinatorially $n$-connected simplicial complex}, which is the central object of our interest.
		\begin{definition}[Combinatorially $n$-connected simplicial complex]
			A $d$-dimensional simplicial complex $X$ is said to be \emph{combinatorially $n$-connected}, for some $0\leq n\leq d$, if it admits a gradient vector field $\V$ with exactly one $\V$-critical vertex and no $\V$-critical simplices of dimensions $1,\ldots,n$.
		\end{definition}
		
	    In the light of the fundamental theorem of discrete Morse theory~\cite{forman-1998,forman-2002}, a combinatorially $n$-connected simplicial complex provides a natural combinatorial counterpart of an $n$-connected topological space. So, a natural combinatorial analogue of classical Dold's theorem should be the following result, which is indeed the main result of our paper. 
	    
		\begin{theorem}[Combinatorial Dold theorem]\label{thm:combinatorial-dold}
			Let $p$ be prime and $n\ge0$. Let $X$ be a combinatorially $n$-connected free $\mathbb{Z}_p$-simplicial complex  and $Y$ be a free $\mathbb{Z}_p$-simplicial complex of dimension at most $n$. Then there is no $\mathbb{Z}_p$-equivariant simplicial map from $X$ to $Y$.
		\end{theorem}
		
	    By a free $\mathbb{Z}_p$-simplicial complex $X$ (here $p$ is a prime) we mean that the group $\mathbb{Z}_p$ acts on $X$ simplicially and freely (i.e., the action of every element of $\mathbb{Z}_p$ on $X$ is simplicial and no nonidentity element of $\mathbb{Z}_p$ fixes a nonempty simplex of $X$ setwise). 
	    
	    Note that Theorem~\ref{thm:combinatorial-dold}
	    is a purely combinatorial result, and so deserves a purely combinatorial proof. In this paper we provide a self-contained and purely combinatorial proof. It is also worth mentioning that Theorem~\ref{thm:combinatorial-dold} is fairly general, in the sense that a number of $\mathbb{Z}_p$-Borsuk--Ulam or Tucker type results (see, for example,~\cite{ziegler-2002,meunier-2011}) follow from Theorem~\ref{thm:combinatorial-dold}. The combinatorial Dold theorem may also be more effective than the topological version in many concrete applications (in the context of topological combinatorics). Since the simplicial complexes arising in many problems in topological combinatorics are fairly complicated, it is often difficult to determine their higher homotopy groups and even their homology groups. In this situation one often resorts to discrete Morse theory to determine the topology of the underlying simplicial complex. In other words, checking the homotopy or homology vanishing conditions often reduces to finding appropriate gradient vector fields in the very first place.
	    

\section{Preliminaries}

An \emph{(abstract) simplicial complex} $X$ is a nonempty finite
collection of finite sets such that
if $\sigma\in X$ and $\tau\subseteq\sigma$, then $\tau\in X$. An element of $X$ is called a \emph{simplex} of $X$. The \emph{dimension} of a simplex $\sigma$ is defined as $\dim(\sigma)=|\sigma|-1$. If a simplex has dimension $q$, then we say that it is a $q$-simplex. The dimension of $X$, denoted by $\dim(X)$, is defined by $\dim(X)=\max\{\dim(\sigma):\sigma\in X\}$. A simplex $\sigma\in X$ is called \emph{maximal} if it is
not a proper subset of any other simplex in $X$.
The \emph{vertex set} of $X$, denoted by $V(X)$, is defined by $
V(X)=\bigcup_{\sigma\in X}\sigma$. The elements of $V(X)$ are called \emph{vertices} of $X$.
For any $\sigma,\tau\in X$, the simplex $\tau$ is called
a \emph{face} of $\sigma$ if $\tau\subseteq\sigma$.
If $\tau\subsetneq\sigma$, then $\tau$ is called a
\emph{proper face} of $\sigma$.
A face $\tau$ of $\sigma$ is called a \emph{facet} of $\sigma$
if $\dim(\tau)=\dim(\sigma)-1$. If $Y$ is a simplicial complex such that $Y\subseteq X$, then $Y$ is said to be a subcomplex of $X$. For any $0\leq q \leq\dim(X)$, the $q$-skeleton of $X$ is the subcomplex $\{\sigma\in X: \dim(\sigma)\leq q\}$.

Let $X$ and $Y$ be two simplicial complexes with disjoint
vertex sets. The \emph{join} of $X$ and $Y$, denoted by
$X*Y$, is the simplicial complex defined by $
X*Y=\{\sigma\cup\tau:\sigma\in X,\ \tau\in Y\}$.
A simplicial complex $X$ is called a \emph{simplicial cone} with apex $v$
if $X=v*Y$ for some simplicial complex $Y$ such that $v\notin V(Y)$. In this case, $Y$ is called the \emph{base} of the cone $X$.

The \emph{barycentric subdivision} of $X$, denoted by
$\Bd(X)$, is the simplicial complex whose vertices are
the nonempty simplices of $X$, and whose nonempty simplices
are the sets $\{\sigma_0,\sigma_1,\ldots,\sigma_k\}$,
where $\emptyset\neq\sigma_0\subsetneq\sigma_1
\subsetneq\cdots\subsetneq\sigma_k$ is a chain of simplices in $X$. We need the following fact about barycentric subdivision of a combinatorially $n$-connected simplicial complex.
\begin{lemma}\label{lem:subdivision}
	If $X$ is a combinatorially $n$-connected simplicial complex, then $\Bd(X)$ is also a combinatorially $n$-connected simplicial complex. 
\end{lemma}
\begin{proof}
	Theorem~1.1 in~\cite{zhukova-2018} constructs a gradient vector
	field on $\Bd(X)$ from a given gradient vector field on $X$ whose critical simplices are in a
	dimension-preserving bijection with the critical simplices of the
	original gradient vector field on $X$. This construction yields our lemma.
\end{proof}

Let $G$ be a finite group.
A \emph{$G$-simplicial complex} is a simplicial complex
$X$ equipped with an action of $G$ on $V(X)$ such that
$g\cdot\sigma\in X$ for every $g\in G$ and $\sigma\in X$,
where $g\cdot\sigma=\{g\cdot v:v\in\sigma\}$. A $G$-simplicial complex $X$ is called a
\emph{free $G$-simplicial complex} if the action of
$G$ on $X$ is free, that is, $g\cdot\sigma\neq\sigma$
for every nonidentity element $g\in G$ and every
nonempty simplex $\sigma\in X$.

A \emph{simplicial map} $f:X\to Y$ is a map
$f:V(X)\to V(Y)$ such that $
\{f(v_0),\ldots,f(v_k)\}\in Y$ whenever $\{v_0,\ldots,v_k\}\in X$.
If $X$ and $Y$ are $G$-simplicial complexes,
then a simplicial map $f:X\to Y$ is called
\emph{$G$-equivariant} if $f(g\cdot v)=g\cdot f(v)$
for every $g\in G$ and $v\in V(X)$.

Let $X$ be a simplicial complex whose vertex set is equipped
with a total order. An \emph{orientation} of a simplex is
an equivalence class of orderings of its vertices, where two
orderings are equivalent if they differ by an even permutation.
If $\sigma=\{v_{i_0},\ldots,v_{i_q}\}$,
$v_{i_0}<\cdots<v_{i_q}$,
then we assign to $\sigma$ the orientation
$[v_{i_0},\ldots,v_{i_q}]$ induced by the vertex order. For any permutation $\pi$ of $\{0,\ldots,q\}$, we
use the convention $[v_{i_{\pi(0)}},\ldots,v_{i_{\pi(q)}}]
=\operatorname{sgn}(\pi)[v_{i_0},\ldots,v_{i_q}]$.

For each integer $q$, let $S_q(X)$ denote the set of
$q$-simplices of $X$ with their assigned orientations. For $0\leq q \leq \dim(X)$, let $C_q(X,\mathbb{Z})$ be the free
abelian group generated by $S_q(X)$. We set $C_q(X,\mathbb{Z})=0$ whenever $q<0$ or $q> \dim(X)$. $C_q(X,\mathbb{Z})$ is called the $q$th \emph{simplicial chain group} of $X$.

Let $\tau=[v_{i_0},\ldots,v_{i_q}]\in S_q(X)$ and let
$\sigma\in S_{q-1}(X)$. The \emph{incidence number} of $\tau$
and $\sigma$ is defined by
\[
[\tau:\sigma]
=
\begin{cases}
(-1)^j,
& \text{if }\sigma=[v_{i_0},\ldots,\widehat{v_{i_j}},
\ldots,v_{i_q}],\\
0, & \text{if }\sigma\text{ is not a facet of }\tau,
\end{cases}
\]
where $\widehat{v_{i_j}}$ indicates the omission of $v_{i_j}$.

The \emph{simplicial boundary operator}
$\partial_q:C_q(X,\mathbb{Z})\to C_{q-1}(X,\mathbb{Z})$
is defined on an oriented $q$-simplex $\tau$ by
\[
\partial_q(\tau)
=
\sum_{\sigma\in S_{q-1}(X)}
[\tau:\sigma]\,\sigma.
\]
This definition is extended linearly to all of
$C_q(X,\mathbb{Z})$.
Since $\partial_{q-1}\circ\partial_q=0$ for every $q\in \mathbb{Z}$,
the chain groups $C_q(X,\mathbb{Z})$, together with the boundary
maps $\partial_q$, form the \emph{simplicial chain complex} of $X$:
\[
\cdots \xrightarrow{\partial_{q+2}}
C_{q+1}(X,\mathbb{Z})
\xrightarrow{\partial_{q+1}}
C_q(X,\mathbb{Z})
\xrightarrow{\partial_q}
C_{q-1}(X,\mathbb{Z})
\xrightarrow{\partial_{q-1}}\cdots.
\]
We denote this chain complex by $C_{\#}(X,\mathbb{Z})$.
A chain $z\in C_q(X,\mathbb{Z})$ is called a \emph{$q$-cycle}
if $\partial_q(z)=0$. A chain $z\in C_q(X,\mathbb{Z})$ is called
a \emph{$q$-boundary} if $z=\partial_{q+1}(c)$ for some
$c\in C_{q+1}(X,\mathbb{Z})$. Let $z\in C_q(X,\mathbb{Z})$ be a chain such that $z=\sum_{i=1}^m s_i\sigma_i$, where $s_i \in \mathbb{Z}\setminus\{0\}$ and $\sigma_i\in S_q(X)$ for $i\in \{1, \ldots, m\}$, then we say that $z$ is supported on the simplices $\sigma_1, \sigma_2, \ldots, \sigma_m$. 

For a $G$-simplicial complex $X$, the simplicial action of $G$ on $X$ induces an action on the simplicial chain
complex $C_{\#}(X,\mathbb{Z})$. In particular, for a $q$-chain
$c=\sum_i a_i\sigma_i\in C_q(X,\mathbb{Z})$
and $g\in G$, the induced action is given by $g\cdot c=\sum_i a_i(g\cdot\sigma_i)$. 
This action commutes with the boundary operators,
that is, $\partial_q(g\cdot c)=g\cdot\bigl(\partial_q(c)\bigr)$. 

If
$X$ is a $G$-simplicial complex, then
$\Bd(X)$ inherits a simplicial $G$-action.
For each nonempty simplex $\sigma$ of $X$, let $v_\sigma$
denote the corresponding vertex of $\Bd(X)$. Then the induced action is $
g\cdot v_\sigma = v_{g\cdot\sigma}$. Moreover, if $X$ is a free $G$-simplicial complex, then $\Bd(X)$ is also a free $G$-simplicial complex.

Let $X$ and $Y$ be two $G$-simplicial complexes.
A family of group homomorphisms $\phi_q:C_q(X,\mathbb{Z})
\longrightarrow C_q(Y,\mathbb{Z})$, $q\in \mathbb{Z}$,
is called a \emph{chain map} if $\partial_q^Y\circ\phi_q
=
\phi_{q-1}\circ\partial_q^X$,
for every $q\geq 1$, where $\partial_q^X$
and $\partial_q^Y$ denote the boundary operators
of $X$ and $Y$, respectively.
Furthermore, a chain map $\phi_{\#}$ is called
\emph{$G$-equivariant} if $\phi_q(g\cdot c)=g\cdot\phi_q(c)$ for every $q\in \mathbb{Z}$, $g\in G$, and
$c\in C_q(X,\mathbb{Z})$.

Let $f:X\to Y$ be a simplicial map. For every $q\in \mathbb{Z}$, define $f_q:C_q(X,\mathbb{Z})\longrightarrow C_q(Y,\mathbb{Z})$ on oriented simplices by
\[
f_q([v_0,\ldots,v_q])=
\begin{cases}
[f(v_0),\ldots,f(v_q)],
& \text{if }f(v_0),\ldots,f(v_q)\text{ are distinct},\\
0, & \text{otherwise},
\end{cases}
\]
and extend it linearly. One may verify that $\partial_q^Y\circ f_q=f_{q-1}\circ\partial_q^X$
for every $q\in \mathbb{Z}$. Hence $f_{\#}:C_{\#}(X,\mathbb{Z})
\longrightarrow C_{\#}(Y,\mathbb{Z})$
is a chain map, called the \emph{chain map induced by $f$}. If
$X$ and $Y$ are $G$-simplicial complexes and $f$ is
$G$-equivariant, then $f_{\#}$ is also $G$-equivariant. For a chain map $\phi_\#:C_\#(X,\mathbb{Z})\to C_\#(X,\mathbb{Z})$, the \emph{Lefschetz number} of $\phi_\#$ is defined as
\[
\Lambda(\phi_\#)=\sum_{q\geq 0}(-1)^q\operatorname{tr}(\phi_q).
\]
Here $\operatorname{tr}(\phi_q)$ denotes the trace of $\phi_q$. This sum is finite because $X$ is finite.

Let $\V$ be a gradient
vector field on $X$. If
$(\alpha,\beta)\in\V$, then $\alpha$ is called
\emph{upward $\V$-regular} and $\beta$ is called
\emph{downward $\V$-regular}. For an upward $\V$-regular
simplex $\alpha$, we write $\V(\alpha)=\beta$. Thus every
noncritical simplex is either upward or downward $\V$-regular.

For a $\V$-trajectory
\[
P:\beta_0^{(q)},\alpha_1^{(q-1)},\beta_1^{(q)},
\ldots,\alpha_r^{(q-1)},\beta_r^{(q)},
\]
we call $\beta_0$ and $\beta_r$ the \emph{initial simplex}
and the \emph{terminal simplex} of $P$, respectively, and write $\inn(P)=\beta_0, \trr(P)=\beta_r$.
If $r\geq 1$, we define the \emph{weight} of $P$ by
\[
w(P)
=
\prod_{i=1}^{r}
\left(
-[\beta_{i-1}:\alpha_i]
[\beta_i:\alpha_i]
\right).
\]
When $r=0$, the trajectory is called \emph{trivial}, and its
weight is defined to be $1$.

\begin{definition}[Critical chain]
	Let $X$ be a simplicial complex, let $\V$ be a gradient
	vector field on $X$, and let $\sigma$ be a $\V$-critical
	simplex. We define the \emph{critical chain} of $\sigma$ with
	respect to $\V$ by
	\[
	\overrightarrow{\sigma}^{(\V)}
	=
	\sum_{\substack{
	P\text{ is a }\V\text{-trajectory,}\\
	\inn(P)=\sigma
	}}
	w(P)\,\trr(P).
	\]
\end{definition}
Since $X$ is finite and $\V$ admits no nontrivial
closed trajectories, the above sum is finite.
\section{Proof of the main theorem} 
The following lemma, due to Ziegler \cite[Lemma 6.1]{ziegler-2002}, plays a crucial role in the proof of our main theorem. For the sake of completeness, here we choose to provide a new and direct proof of the following lemma without using the notion of chain homotopy.  
\begin{lemma}\label{prop:cone-lefschetz}
		Let $X$ be a simplicial cone
	and let $f_\#: C_\#(X,\mathbb{Z}) \longrightarrow C_\#(X,\mathbb{Z})$
	be a chain map such that $f_0(v)\in S_0(X)$, for every $v\in S_0(X)$, that is, $f_0$ maps vertices to vertices. Then $\Lambda(f_\#) =1$.
\end{lemma}

\begin{proof}
Let $X=v*Y$, where $v$ is the apex and $Y$ is the base. For $0 \leq q \leq \dim(X)$, we note that \[S_q(X)= \{v*\tau:\tau\in S_{q-1}(Y)\}
\sqcup
\{\sigma:\sigma\in S_q(Y)\},\]
where, for $\tau=[v_0, \ldots, v_{q-1}]$, $v*\tau= [v,v_0, \ldots, v_{q-1}]$. For $0 \leq q \leq \dim(X)$,
the set $S_q(X)$ is the standard basis of $C_q(X,\mathbb{Z})$. For any $q$-simplex $\sigma \in Y$, we define $b_\sigma=\partial_{q+1}(v*\sigma)$. The coefficient of $\sigma$ in $b_\sigma$ is $1$, and every
other basis element with a nonzero coefficient in $b_\sigma$
contains $v$. Thus replacing each $\sigma\in S_q(Y)$ by
$b_\sigma$ gives the basis
\[
\mathcal{B}_q
=\{v*\tau:\tau\in S_{q-1}(Y)\}
\sqcup
\{b_\sigma:\sigma\in S_q(Y)\}.
\]
For any $c\in C_q(X,\mathbb{Z})$ and $a\in \mathcal{B}_q$, let $\langle c:a \rangle$ be
the coefficient of $a$ in $c$, where $c$ is represented as a linear combination of the elements of $\mathcal{B}_q$. For $q\geq1$ and $\tau \in S_{q-1}(Y)$, the chain map identity gives
\begin{align}\label{eq:coefficient}
\nonumber &f_{q-1}\bigl(\partial_{q}(v*\tau)\bigr)=\partial_{q}\bigl(f_{q}(v*\tau)\bigr)\\
\nonumber \implies & f_{q-1}\bigl(b_\tau\bigr)=\partial_{q}\bigl(\sum_{\tau' \in S_{q-1}(Y)} \langle f_q(v*\tau): v*\tau'\rangle\cdot v*\tau' + \sum_{\sigma\in S_q(Y)}\langle f_q(v*\tau): b_{\sigma}\rangle\cdot b_\sigma\bigr)\\
\nonumber \implies & f_{q-1}\bigl(b_\tau\bigr)=\sum_{\tau' \in S_{q-1}(Y)} \langle f_q(v*\tau): v*\tau'\rangle\cdot \partial_q(v*\tau') + \sum_{\sigma\in S_q(Y)}\langle f_q(v*\tau): b_{\sigma}\rangle\cdot \partial_q(b_\sigma)\\
\nonumber \implies & f_{q-1}\bigl(b_\tau\bigr)=\sum_{\tau' \in S_{q-1}(Y)} \langle f_q(v*\tau): v*\tau'\rangle\cdot b_{\tau'}\\
\implies & \langle f_{q-1}\bigl(b_\tau\bigr): b_\tau\rangle=\langle f_q(v*\tau): v*\tau\rangle.
\end{align}
Since the trace is invariant under a change of basis, computing the trace of $f_q$ with respect to the basis $\mathcal{B}_q$, we obtain
\begin{align*}
\Lambda(f_\#)
&= \sum_{q\ge 0}(-1)^q\operatorname{tr}(f_q) \\
&= \sum_{q\ge 0}(-1)^q
   \sum_{a\in\mathcal{B}_q}\langle f_q(a):a\rangle \\
&= \langle f_0(v):v\rangle
   + \sum_{q\ge 0}(-1)^q
     \sum_{\sigma\in S_q(Y)}
       \langle f_q(b_\sigma):b_\sigma\rangle
   + \sum_{q\ge 1}(-1)^q
     \sum_{\tau\in S_{q-1}(Y)}
       \langle f_q(v*\tau):v*\tau\rangle\\
&= \langle f_0(v):v\rangle
   + \sum_{q\ge 0}(-1)^q
     \sum_{\sigma\in S_q(Y)}
       \langle f_q(b_\sigma):b_\sigma\rangle\\
& ~~~+ \sum_{q\ge 1}(-1)^q
     \sum_{\tau\in S_{q-1}(Y)}
       \langle f_{q-1}\bigl(b_\tau\bigr): b_\tau\rangle~\text{(by Equation~\eqref{eq:coefficient})}\\
&= \langle f_0(v):v\rangle
   + \sum_{q\ge 0}(-1)^q
     \sum_{\sigma\in S_q(Y)}
       \langle f_q(b_\sigma):b_\sigma\rangle
   - \sum_{q\ge 0}(-1)^q
     \sum_{\tau\in S_{q}(Y)}
       \langle f_{q}\bigl(b_\tau\bigr): b_\tau\rangle\\
&= \langle f_0(v):v\rangle.
\end{align*}
By hypothesis, $f_0(v)$ is a vertex of $X$. If $f_0(v)=v$,
the coefficient is $1$. If $f_0(v)=w$ for some $w\in V(Y)$, then $b_w=w-v$. Hence $w=v + b_w$, so the coefficient of $v$ is again $1$. Thus $\Lambda(f_\#)=1$.
\end{proof}

	Let $p$ be a prime and $n\geq 1$ be an integer. Let $\mathbb{Z}_p^{*n}$ be the simplicial complex with vertex set $V(\mathbb{Z}_p^{*n})= \{v_g^j: 0\leq g \leq p-1, 1\leq j \leq n\}$, whose oriented $q$-simplices are given by 
\[
S_q(\mathbb{Z}_p^{*n})
=
\Bigl\{
[v_{g_0}^{j_0},\ldots,v_{g_q}^{j_q}]
:\ 1\le j_0<\cdots<j_q\le n,\ 
   0\le g_k<p \text{ for } 0\le k\le q
\Bigr\}.
\]
The group $\mathbb{Z}_p$ acts diagonally on $\mathbb{Z}_p^{*n}$ by, for $h\in \mathbb{Z}_p$,
\[
h\cdot[v_{g_0}^{j_0},\ldots,v_{g_q}^{j_q}]
=
[v_{h+g_0}^{j_0},\ldots,v_{h+g_q}^{j_q}],
\]
where addition in the subscripts is taken modulo $p$.
 Because the superscripts $j_k$ remain fixed under this action, it preserves the simplicial structure. Moreover, the action is free since no nonidentity element of $\mathbb{Z}_p$ can fix any nonempty simplex.

\begin{proposition}\label{prop:join-obstruction}
There exists no $\mathbb{Z}_p$-equivariant chain map $f_\#: C_\#(\mathbb{Z}_p^{*(n+1)},\mathbb{Z})
	\rightarrow
	C_\#(\mathbb{Z}_p^{*n},\mathbb{Z})$ such that $f_0$ maps vertices to vertices.
\end{proposition}

\begin{proof}
Suppose that such a chain map $f_\#$ exists. We note that
\[
\mathbb{Z}_p^{*(n+1)}
= \{v_0^{n+1},\ldots,v_{p-1}^{n+1}\} * \mathbb{Z}_p^{*n},
\]
where $\{v_0^{n+1},\ldots,v_{p-1}^{n+1}\}$ is the discrete simplicial complex containing the vertices $v_0^{n+1},\ldots,v_{p-1}^{n+1}$. Consider the following diagram
\[C_\#(v_{0}^{n+1}*\mathbb{Z}_p^{*n}, \mathbb{Z})\xrightarrow{\left.f_\#\right|_{C_\#(v_{0}^{n+1}*\mathbb{Z}_p^{*n},\mathbb{Z})}}
 C_\#(\mathbb{Z}_p^{*n}, \mathbb{Z})\xrightarrow{\hspace{2.5em}i_\#\hspace{2.5em}}C_\#(v_{0}^{n+1}*\mathbb{Z}_p^{*n},\mathbb{Z}),\]
where $i_\#$ is the chain map induced by the inclusion map
$i\colon \mathbb{Z}_p^{*n}\hookrightarrow v_0^{n+1}*\mathbb{Z}_p^{*n}$.
Let
\[
\phi_\#
= i_\# \circ
\left.f_\#\right|_{C_\#(v_0^{n+1}*\mathbb{Z}_p^{*n},\mathbb{Z})}.
\]
Since $v_0^{n+1}*\mathbb{Z}_p^{*n}$ is a cone and the chain map $\phi_\#= i_\# \circ
\left.f_\#\right|_{C_\#(v_0^{n+1}*\mathbb{Z}_p^{*n},\mathbb{Z})}$ maps
	vertices to vertices, Lemma~\ref{prop:cone-lefschetz} gives
	$\Lambda(\phi_\#)=1$.

Note that the maximal simplices of $v_0^{n+1}*\mathbb{Z}_p^{*n}$ (which are of dimension $n$) are the generators of the chain group $C_n(v_{0}^{n+1}*\mathbb{Z}_p^{*n}, \mathbb{Z})$ have image $0$ under the chain map
 $\left.f_\#\right|_{C_\#(v_0^{n+1}*\mathbb{Z}_p^{*n},\mathbb{Z})}$. Therefore they do
  not contribute to the trace of $\phi_n$, and hence to $\Lambda(\phi_\#)$. Moreover, the image of $\phi_\#$ lies in
  $C_\#(\mathbb{Z}_p^{*n},\mathbb{Z})$, viewed as a subcomplex
  via $i_\#$. This implies 
\[\Lambda(\phi_\#)=\Lambda(\left.f_\#\right|_{C_\#(\mathbb{Z}_p^{*n},\mathbb{Z})}).\]

Now, being a restriction of a $\mathbb{Z}_p$-equivarient chain map to a $\mathbb{Z}_p$-equivariant
 subcomplex, the chain map $\left.f_\#\right|_{C_\#(\mathbb{Z}_p^{*n},\mathbb{Z})}$ is itself
 $\mathbb{Z}_p$-equivarient. Moreover, $\mathbb{Z}_p^{*n}$ is a free $\mathbb{Z}_p$-simplicial complex. Hence $\Lambda(\left.f_\#\right|_{C_\#(\mathbb{Z}_p^{*n},\mathbb{Z})})$ is divisible by $p$. This is a contradiction.
\end{proof}

\begin{lemma}\label{lem:downward-cycle}
	Let $X$ be a finite simplicial complex, let $q\geq 1$, and let
	$\V$ be a gradient vector field on $X$. If a $q$-chain $c$ is
	supported on the downward $\V$-regular $q$-simplices and
	$\partial_q(c)=0$, then $c=0$.
\end{lemma}

\begin{proof}
    Suppose that $c=\sum_{i=1}^{m}t_i\beta_i, ~t_i\in\mathbb{Z}\setminus\{0\}$,
	is a nonzero cycle, where the $\beta_i$ are distinct downward
	$\V$-regular $q$-simplices. For each $i$, let $\alpha_i$ be the
	unique simplex such that $(\alpha_i,\beta_i)\in\V$.

	Choose a $\V$-trajectory of maximal length whose $q$-simplices
	belong to the support of $c$, and write it as
	\[
	P:\beta_{i_0},\alpha_{i_1},\beta_{i_1},
	\ldots,\alpha_{i_r},\beta_{i_r}.
	\]
	Since $\partial_q(c)=0$, the coefficient of $\alpha_{i_0}$ in
	$\partial_q(c)$ is zero. The contribution of $\alpha_{i_0}$ in $\partial_q(c)$ via $\beta_{i_0}$, $t_{i_0}[\beta_{i_0}:\alpha_{i_0}]$
	is nonzero. Hence there is an index $j\neq i_0$ such that
	$\alpha_{i_0}$ is a facet of $\beta_j$.

	If $\beta_j$ does not occur in $P$, then
	\[
	\beta_j,\alpha_{i_0},\beta_{i_0},
	\alpha_{i_1},\beta_{i_1},\ldots,
	\alpha_{i_r},\beta_{i_r}
	\]
	is a longer $\V$-trajectory whose $q$-simplices belong to the
	support of $c$, which contradicts the maximality of $P$. If
	$\beta_j=\beta_{i_s}$ for some $1\leq s\leq r$, then
	\[
	\beta_{i_s},\alpha_{i_0},\beta_{i_0},
	\alpha_{i_1},\beta_{i_1},\ldots,
	\alpha_{i_s},\beta_{i_s}
	\]
	is a nontrivial closed $\V$-trajectory, again a contradiction.
	Therefore no such nonzero cycle exists.
\end{proof}

\begin{lemma}\label{lem:critical-chain-boundary}
	Let $\V$ be a gradient vector field on a
	simplicial complex $X$, and let $\sigma$ be a
	$\V$-critical $q$-simplex, where $q\geq 1$.
	Then the coefficient of every upward
	$\V$-regular $(q-1)$-simplex in
	$\partial_q(\overrightarrow{\sigma}^{(\V)})$
	is zero.
\end{lemma}

\begin{proof}
	Let $\alpha$ be an upward $\V$-regular
	$(q-1)$-simplex and let $\beta=\V(\alpha)$.
	The coefficient of $\alpha$ in
	$\partial_q(\overrightarrow{\sigma}^{(\V)})$
	is given by
	\[
	\sum_{\substack{
			P\text{ is a }\V\text{-trajectory}\\
			\inn(P)=\sigma
	}}
	w(P)[\trr(P):\alpha].
	\]
	Consider a $\V$-trajectory $P$ beginning at
	$\sigma$ and terminating at a simplex
	$\gamma\neq\beta$ having $\alpha$ as a facet.
	Appending $\alpha,\beta$ to $P$ gives a
	$\V$-trajectory $P'$ satisfying
	\begin{align*}
		&	w(P')
		=
		-w(P)[\gamma:\alpha][\beta:\alpha]\\
		\implies &	w(P')[\beta:\alpha]
		=
		-w(P)[\gamma:\alpha].
	\end{align*}
	Conversely, every $\V$-trajectory beginning at
	$\sigma$ and terminating at $\beta$ is obtained
	in this way, since $\sigma\neq\beta$ and
	$(\alpha,\beta)$ is the unique pair of $\V$
	containing $\beta$.
	Thus the nonzero contributions to the
	coefficient of $\alpha$ occur in cancelling
	pairs. Therefore this coefficient is zero.
\end{proof}
 Readers familiar with discrete Morse theory will realize that the following lemma follows from the fundamental theorem of discrete Morse theory. However, here  we are not allowed to use the fundamental theorem of discrete Morse theory. Instead, we provide a direct constructive combinatorial proof. 
 
\begin{lemma}[Acyclicity lemma]\label{lem:acyclicity}
	Let $X$ be a $d$-dimensional simplicial complex and let $1\leq q\leq d$.
	Let $\V$ be a gradient vector field on $X$ with no $\V$-critical
	$q$-simplices. Then every $q$-cycle in $C_q(X,\mathbb{Z})$ is a boundary.

	More precisely, let $\eta=\sum_{i=1}^n s_i\sigma_i$ be a $q$-cycle, where
	$\sigma_1,\ldots,\sigma_m$ are upward $\V$-regular and
	$\sigma_{m+1},\ldots,\sigma_n$ are downward $\V$-regular.
	For $1\leq i\leq m$, let $\tau_i=\V(\sigma_i)$, let $\V_i$
	be the gradient vector field obtained by deleting $(\sigma_i,\tau_i)$ from $\V$, and let
	$\varepsilon_i=[\tau_i:\sigma_i]$.
	Then
	\[
	\partial_{q+1}\left(
		\sum_{i=1}^m s_i\varepsilon_i\overrightarrow{\tau_i}^{(\V_i)}
	\right)=\eta,
	\]
	where $\overrightarrow{\tau_i}^{(\V_i)}$ is the critical chain
	of $\tau_i$ with respect to $\V_i$.
\end{lemma}

\begin{proof}
    By Lemma~\ref{lem:critical-chain-boundary},
    the coefficient of every upward $\V_i$-regular
    $q$-simplex in
    $\partial_{q+1}(\overrightarrow{\tau_i}^{(\V_i)})$
    is zero. Now if a nontrivial $\V_i$-trajectory beginning at
	$\tau_i$ terminated at a simplex having $\sigma_i$ as a facet,
	then adjoining the step through the deleted pair
	$(\sigma_i,\tau_i)$ would produce a nontrivial closed
	$\V$-trajectory. Thus no nontrivial trajectory contributes to
	the coefficient of $\sigma_i$ in
	$\partial_{q+1}(\overrightarrow{\tau_i}^{(\V_i)})$. Hence, the coefficient of $\sigma_i$ in
	$\partial_{q+1}(\overrightarrow{\tau_i}^{(\V_i)})$ is
	$\varepsilon_i$, which arises from the trivial trajectory. Since $\V$ has no critical $q$-simplices, it
	follows that
	\[
	\partial_{q+1}(\overrightarrow{\tau_i}^{(\V_i)})
	=\varepsilon_i\sigma_i+d_i,
	\]
	where $d_i$ is a $q$-chain supported on the downward $\V$-regular
	$q$-simplices. Let $
	\xi=
	\sum_{i=1}^{m}
	s_i\varepsilon_i\overrightarrow{\tau_i}^{(\V_i)}$. We get
	\begin{align*}
		\partial_{q+1}(\xi)
		&=\sum_{i=1}^{m}s_i\varepsilon_i
		(\varepsilon_i\sigma_i+d_i)\\
		&=\sum_{i=1}^{m}s_i\sigma_i
		+\sum_{i=1}^{m}s_i\varepsilon_i d_i.
	\end{align*}
	Since
	\[
	\eta=\sum_{i=1}^{n}s_i\sigma_i,
	\]
	we obtain
	\[
	\partial_{q+1}(\xi)-\eta
	=
	\sum_{i=1}^{m}s_i\varepsilon_i d_i
	-
	\sum_{i=m+1}^{n}s_i\sigma_i.
	\]
	Let $\rho=\sum_{i=1}^{m}s_i\varepsilon_i d_i-\sum_{i=m+1}^n s_i\sigma_i$. Now, $\rho$ is supported on the downward $\V$-regular $q$-simplices, and we have
	\[
	\partial_q(\rho)=\partial_q(\partial_{q+1}(\xi)-\eta)=\partial_q(\partial_{q+1}(\xi))-\partial_q(\eta)=0.
	\]
	Therefore, by Lemma~\ref{lem:downward-cycle} we obtain $\rho=0$. This implies
	$\partial_{q+1}(\xi)=\eta$.
\end{proof}

\begin{proposition}\label{prop:source-chain-map}
	Let $p$ be a prime and let $n\geq 0$. If $X$ is a
	combinatorially $n$-connected free $\mathbb{Z}_p$-simplicial
	complex, then there exists a $\mathbb{Z}_p$-equivariant chain map
	\[
	\chi_\#:C_\#(\mathbb{Z}_p^{*(n+2)},\mathbb{Z})
	\longrightarrow C_\#(\Bd(X),\mathbb{Z})
	\]
	that maps vertices to vertices.
\end{proposition}

\begin{proof}
We construct the required chain map $\chi_\#$
by recursively defining the homomorphisms
$\chi_0,\chi_1,\ldots,\chi_{n+1}$. We first claim that $\dim (X)\geq n+1$. Suppose that $\dim X\leq n$, and let $a_q$
be the number of $q$-simplices of $X$. Since $X$ is a combinatorially $n$-connected simplicial complex, there exists a gradient
vector field with one critical vertex and no other critical
simplices. Every matched pair consists of simplices in
consecutive dimensions, and hence the regular simplices contribute nothing to the alternating sum $\sum_{q\geq0}(-1)^qa_q$, and the critical vertex contributes $1$ in the sum. Therefore $
\sum_{q\geq 0}(-1)^qa_q=1$.
On the other hand, the free $\mathbb{Z}_p$-action partitions
the $q$-simplices into orbits of size $p$. Thus $p$ divides
$a_q$ for every $q$, which is a contradiction. This
proves the claim. By Lemma~\ref{lem:subdivision}, $\Bd(X)$ is also a combinatorially $n$-connected simplicial complex. Let $\V$ be a gradient vector field on $\Bd(X)$ with exactly one critical vertex and no
critical simplices in dimensions $1,\ldots,n$. 


\medskip
\noindent\textbf{Construction of $\chi_0$:} The generators of $C_0(\mathbb{Z}_p^{*(n+2)}, \mathbb{Z})$ are the vertices of the simplicial complex $\mathbb{Z}_p^{*(n+2)}$, which are of the form $v_g^j$ where $g \in \{0,\ldots,p-1\}$ and $j \in \{1, 2, \dots, n+2\}$. The generators of $C_0(\Bd(X), \mathbb{Z})$ are the vertices of $\Bd(X)$. Let $v_\sigma$ be the vertex of $\Bd(X)$ corresponding to a simplex $\sigma \in X$. First, we choose a set of simplices in $X$, $\{\sigma_0, \sigma_1, \ldots, \sigma_{n+1}\}$, such that $\dim(\sigma_j) = j$ for all $j \in \{0, 1, \dots, n+1\}$. We define the map $\chi_0$ on the vertices of the form $v_0^j$ such that 
$\chi_0(v_0^j) = v_{\sigma_{j-1}}$, for all  $j \in \{1, 2, \dots, n+2\}$.
Then we define $\chi_0$ on the remaining vertices as
$
\chi_0(v_g^j)=g\cdot v_{\sigma_{j-1}}$,  for $g\in \{1,\ldots,p-1\}$.
Since the vertex
$g\cdot v_{\sigma_{j-1}}$ is a vertex of $\Bd(X)$, $\chi_0$
maps vertices to vertices. Moreover, for every
$h\in\mathbb{Z}_p$,
\[
\chi_0(h \cdot v_g^j) = \chi_0(v_{h+g}^j) = (h+g) \cdot v_{\sigma_{j-1}} = h \cdot (g \cdot v_{\sigma_{j-1}}) = h \cdot \chi_0(v_g^j).
\]
Extending $\chi_0$ linearly,
we obtain a $\mathbb{Z}_p$-equivariant
homomorphism $\chi_0:C_0(\mathbb{Z}_p^{*(n+2)},\mathbb{Z})
\longrightarrow C_0(\Bd(X),\mathbb{Z})$.

\medskip
\noindent\textbf{Construction of $\chi_1$:} We first consider the 1-simplices in $\mathbb{Z}_p^{*(n+2)}$ of the form $e_0 = [v_0^{j_1}, v_g^{j_2}]$, where $1 \le j_1 < j_2 \le n+2$, and $g\in \{0,\ldots,p-1\}$. We have $\partial_1^{\mathbb{Z}_p^{*(n+2)}}(e_0) = v_g^{j_2} - v_0^{j_1}$. Let $\chi_0(v_0^{j_1})=w'_1$ and $\chi_0(v_g^{j_2}) =w'_2$. To satisfy the chain map identity, we must define $\chi_1(e_0)$ as a 1-chain in $\Bd(X)$ such that $\partial_1(\chi_1(e_0))=w'_2 - w'_1$. Recall that $\V$ is a gradient vector field on $\Bd(X)$ with no $\V$-critical simplices of dimension up to $n$, except for exactly one $0$-simplex. The gradient vector field $\V$ induces a spanning tree on the 1-skeleton of $\Bd(X)$, where the vertices are the $0$-simplices and the edges of the spanning tree are the downward $\V$-regular 1-simplices. Since this graph is a spanning tree, there exists a unique path between $w'_1$ and $w'_2$. Let the path be
\[
\Gamma(w'_1, w'_2) = (u_0, \tau_1, u_1, \tau_2, u_2, \dots, \tau_m, u_m),
\]
where $u_0 = w'_1$, $u_m = w'_2$, and each $\tau_i = \{u_{i-1}, u_i\}$ is a 1-simplex in $\Bd(X)$ for $i \in \{1, 2, \dots, m\}$. Without loss of generality, let us assume each 1-simplex $\tau_i$, $i\in \{1,\ldots, m\}$, has the orientation $[u_{i-1}, u_i]$. We define the image of $e_0$ under $\chi_1$ as 
\[
\chi_1(e_0) = \sum_{i=1}^m [u_{i-1}, u_i].
\]
We can verify that $\partial_1(\chi_1(e_0))=w'_2 - w'_1$. We extend this definition equivariantly to all 1-simplices in
 $\mathbb{Z}_p^{*(n+2)}$ such that, for any arbitrary 1-simplex $e = [v_{g_1}^{j_1}, v_{g_2}^{j_2}], j_1< j_2$, we have
\[
\chi_1(e) = \chi_1(g_1 \cdot [v_0^{j_1}, v_{g_2-g_1}^{j_2}])=g_1 \cdot \chi_1([v_0^{j_1}, v_{g_2-g_1}^{j_2}]).
\]
We finally extend $\chi_1$ linearly to all of $C_1(\mathbb{Z}_p^{*(n+2)}, \mathbb{Z})$. The map $\chi_1$ is $\mathbb{Z}_p$-equivariant by construction. Moreover, we have
\begin{align*}
	\partial^{\Bd(X)}_1 \big( \chi_1(e) \big) &= \partial^{\Bd(X)}_1 \left( \chi_1(g_1 \cdot [v_0^{j_1}, v_{g_2-g_1}^{j_2}])\right) \\
	&= \partial^{\Bd(X)}_1 \left( g_1 \cdot \chi_1([v_0^{j_1}, v_{g_2-g_1}^{j_2}]) \right)  \\
	&= g_1 \cdot \partial^{\Bd(X)}_1 \left(  \chi_1([v_0^{j_1}, v_{g_2-g_1}^{j_2}]) \right)  \\
	&= g_1 \cdot \left(\chi_0(v_{g_2-g_1}^{j_2}) -\chi_0(v_0^{j_1}) \right)\\
	&= g_1 \cdot \chi_0(v_{g_2-g_1}^{j_2}) -g_1 \cdot \chi_0(v_0^{j_1}) \\
	&= \chi_0(g_1 \cdot v_{g_2-g_1}^{j_2}) - \chi_0(g_1 \cdot v_0^{j_1}) \\
	&= \chi_0(v_{g_2}^{j_2}) - \chi_0(v_{g_1}^{j_1}) \\
	&= \chi_0(v_{g_2}^{j_2}- v_{g_1}^{j_1}) \\
	&= \chi_0 \big(\partial^{\mathbb{Z}_p^{*(n+2)}}_1(e)\big).
\end{align*}
Hence, the chain map identity $\partial_1^{\Bd(X)} \circ \chi_1 = \chi_0 \circ \partial_1^{\mathbb{Z}_p^{*(n+2)}}$ holds for all 1-chains.

\medskip
\noindent
\textbf{Construction of $\chi_q$ for $2\leq q\leq n+1$:} 
Suppose that the $\mathbb{Z}_p$-equivariant
homomorphisms $\chi_0,\ldots,\chi_{q-1}$ have
already been constructed and satisfy the chain
map identities in the corresponding dimensions. We first define $\chi_q$ for the $q$-simplices of the form
$
s_0 = [v_0^{j_1}, v_{g_2}^{j_2}, \dots, v_{g_{q+1}}^{j_{q+1}}]$,
where $j_1 < j_2 < \dots < j_{q+1}$. Let
\[
z=
\chi_{q-1}
\left(
\partial_q^{\mathbb{Z}_p^{*(n+2)}}(s_0)
\right).
\]
By the induction hypothesis, we have
\begin{align*}
	\partial_{q-1}^{\Bd(X)}(z)
	&=
	\partial_{q-1}^{\Bd(X)}
	\chi_{q-1}
	\left(
	\partial_q^{\mathbb{Z}_p^{*(n+2)}}(s_0)
	\right)\\
	&=
	\chi_{q-2}
	\left(
	\partial_{q-1}^{\mathbb{Z}_p^{*(n+2)}} \circ
	\partial_q^{\mathbb{Z}_p^{*(n+2)}}(s_0)
	\right)\\
	&=0.
\end{align*}
Thus $z$ is a $(q-1)$-cycle in
$C_{q-1}(\Bd(X),\mathbb{Z})$. Since $1\leq q-1\leq n$, there are no
$\V$-critical $(q-1)$-simplices.
Hence, by Lemma~\ref{lem:acyclicity}, there
exists a $q$-chain
$\eta\in C_q(\Bd(X),\mathbb{Z})$ such that
$
\partial_q^{\Bd(X)}(\eta)=z$.
We define
$
\chi_q(s_0)=\eta$.
Now, every $q$-simplex with its assigned orientation
$s=[v_{g_1}^{j_1},v_{g_2}^{j_2},\ldots,
v_{g_{q+1}}^{j_{q+1}}]$
can be uniquely written as $s=g_1\cdot s'_0$,
where
$s'_0=
[v_0^{j_1},v_{g_2-g_1}^{j_2},\ldots,
v_{g_{q+1}-g_1}^{j_{q+1}}]$.
We define
$\chi_q(s)=g_1\cdot\chi_q(s'_0)$
and extend $\chi_q$ $\mathbb{Z}$-linearly
to all of $C_q(\mathbb{Z}_p^{*(n+2)},\mathbb{Z})$. By construction, $\chi_q$ is
$\mathbb{Z}_p$-equivariant. Moreover,
\begin{align*}
	\partial_q^{\Bd(X)}(\chi_q(s))
	&=
	g_1\cdot
	\partial_q^{\Bd(X)}(\chi_q(s'_0))\\
	&=
	g_1\cdot\chi_{q-1}
	\left(
	\partial_q^{\mathbb{Z}_p^{*(n+2)}}(s'_0)
	\right)\\
	&=
	\chi_{q-1}
	\left(
	\partial_q^{\mathbb{Z}_p^{*(n+2)}}(s)
	\right).
\end{align*}

Thus the required chain map identity holds.
This completes the recursive construction of
the $\mathbb{Z}_p$-equivariant chain map
$\chi_\#$.
\end{proof}

\begin{proposition}\label{prop:target-chain-map}
	Let $p$ be a prime and let $n\geq 0$. If $Y$ is a free
	$\mathbb{Z}_p$-simplicial complex with $\dim Y\leq n$, then
	there exists a $\mathbb{Z}_p$-equivariant simplicial map
	\[
	\psi:\Bd(Y)\longrightarrow\mathbb{Z}_p^{*(n+1)}.
	\]
\end{proposition}
\begin{proof}
Since $Y$ is a free $\mathbb{Z}_p$-simplicial
complex, so is $\Bd(Y)$. Choose a set
$\Gamma\subseteq V(\Bd(Y))$ containing
exactly one representative from each
$\mathbb{Z}_p$-orbit, that is,
\[V(\Bd(Y))=\sqcup_{w\in \Gamma} \{g\cdot w : g\in\mathbb{Z}_p\}.\]
 Since the action on $Y$ is free,
no nonidentity element fixes a nonempty simplex of $Y$.
Hence no nonidentity element fixes a vertex of $\Bd(Y)$,
and every vertex of $\Bd(Y)$ has a unique expression
$g\cdot w$ with $g\in\mathbb{Z}_p$ and $w\in\Gamma$.

For a vertex $v_\sigma$ of $\Bd(Y)$, set
\[
c(v_\sigma)=\dim(\sigma)+1.
\]
Since $\dim Y\leq n$, we have $1\leq c(v_\sigma)\leq n+1$.
For any $w\in\Gamma$, we define $\psi(w)=v_0^{c(w)}$.
We now extend $\psi$ to $V(\Bd(Y))$ by defining
\[
\psi(g\cdot w)=g\cdot\psi(w)=v_g^{c(w)}
\]
for every $g\in\mathbb{Z}_p$ and $w\in\Gamma$.
The uniqueness of this expression makes the vertex map well
defined. We now show that it is simplicial and
$\mathbb{Z}_p$-equivariant.

Let $\tau$ be a simplex of $\Bd(Y)$, where
\[
\tau=\{v_{\sigma_0},v_{\sigma_1},\dots,v_{\sigma_q}\}
\quad\text{and}\quad
\sigma_0\subsetneq\sigma_1\subsetneq\dots\subsetneq\sigma_q.
\]
For each $i$, write $v_{\sigma_i}=g_i\cdot w_i$ with
$g_i\in\mathbb{Z}_p$ and $w_i\in\Gamma$. Since the action
preserves dimension, $c(w_i)=c(v_{\sigma_i})=\dim(\sigma_i)+1$. Hence $c(w_0)<c(w_1)<\cdots<c(w_q)$. Consequently, $\psi(\tau)=\{v_{g_0}^{c(w_0)},v_{g_1}^{c(w_1)},\dots,v_{g_q}^{c(w_q)}\}$ is a simplex of $\mathbb{Z}_p^{*(n+1)}$. Thus $\psi$ is simplicial.

To verify equivariance, let $h\in\mathbb{Z}_p$ and let
$g\cdot w$ be any vertex of $\Bd(Y)$, with
$g\in\mathbb{Z}_p$ and $w\in\Gamma$. Then
\[
\psi\bigl(h\cdot(g\cdot w)\bigr)
= \psi\bigl((h+g)\cdot w\bigr)
= v_{h+g}^{c(w)}
= h\cdot v_g^{c(w)}
= h\cdot\psi(g\cdot w).
\]
Thus $\psi$ is $\mathbb{Z}_p$-equivariant.
\end{proof}
Now we prove our main theorem.

\begin{proof}[Proof of Theorem~\ref{thm:combinatorial-dold}]
Let us assume that there exists a
$\mathbb{Z}_p$-equivariant simplicial map $f:X\to Y$. Let  $
f^\prime:\Bd(X)\longrightarrow\Bd(Y)$ be the simplicial map defined 
on the vertices of $\Bd(X)$ such that $f^\prime(v_\sigma)=v_{f(\sigma)}$, for every nonempty simplex $\sigma\in X$. We observe that $f^\prime$ is a $\mathbb{Z}_p$-equivariant simplicial map and thus induces a
$\mathbb{Z}_p$-equivariant chain map
\[
f^\prime_{\#}:C_{\#}(\Bd(X),\mathbb{Z})
\longrightarrow C_{\#}(\Bd(Y),\mathbb{Z}).
\]

By Propositions~\ref{prop:source-chain-map} and
\ref{prop:target-chain-map}, there exist a $\mathbb{Z}_p$-equivariant chain map $
	\chi_\#:C_\#(\mathbb{Z}_p^{*(n+2)},\mathbb{Z})
	\longrightarrow C_\#(\Bd(X),\mathbb{Z})$ that maps vertices to vertices and a $\mathbb{Z}_p$-equivariant simplicial map $\psi:\Bd(Y)\longrightarrow\mathbb{Z}_p^{*(n+1)}$. Let $\psi_\#$ be the chain map induced by $\psi$. Since $\psi_\#$ is a chain map induced by a simplicial map, it maps vertices to vertices. Now consider the following diagram.
\[
\begin{tikzcd}[column sep=large]
C_{\#}(\mathbb{Z}_p^{*(n+2)},\mathbb{Z})
\arrow[r,"\chi_{\#}"] &
C_{\#}(\Bd(X),\mathbb{Z})
\arrow[r,"f^\prime_{\#}"] &
C_{\#}(\Bd(Y),\mathbb{Z})
\arrow[r,"\psi_{\#}"] &
C_{\#}(\mathbb{Z}_p^{*(n+1)},\mathbb{Z}).
\end{tikzcd}
\]
Let $\theta_\#:\ C_\#(\mathbb{Z}_p^{*(n+2)},\mathbb{Z})\longrightarrow C_\#(\mathbb{Z}_p^{*(n+1)},\mathbb{Z})$ be the composition of the three chain maps in the above diagram, that is $
\theta_\#=\psi_\#\circ f^\prime_\#\circ\chi_\#$. Each map in the composition is a $\mathbb{Z}_p$-equivariant chain map that maps vertices to vertices. Hence $\theta_\#$ is a $\mathbb{Z}_p$-equivariant chain map that maps vertices to vertices. This contradicts Proposition~\ref{prop:join-obstruction}, applied with $n+1$ in place of $n$. Therefore no $\mathbb{Z}_p$-equivariant simplicial map $f:X\to Y$ exists.
\end{proof}

\bibliographystyle{plainurl}

\end{document}